\documentclass[preprint,12pt]{elsarticle}
\usepackage[T1]{fontenc}
\usepackage{lmodern}
\usepackage[english]{babel}
\usepackage{amsmath,amssymb,amsthm}
\usepackage{hyperref}
\hypersetup{hidelinks,pdftitle={The Fox-Wright function in the case m = 3},pdfauthor={Fábio Rodrigues Lucas}}
\journal{Journal of Mathematical Analysis and Applications}
\newtheorem{theorem}{Theorem}[section]
\newtheorem{lemma}[theorem]{Lemma}
\newtheorem{proposition}[theorem]{Proposition}
\newtheorem{corollary}[theorem]{Corollary}
\theoremstyle{definition}
\newtheorem{definition}{Definition}[section]
\theoremstyle{remark}
\newtheorem{remark}[theorem]{Remark}
\newcommand{\LP}{\mathcal{LP}^{+}}
\newcommand{\dd}{\,\mathrm{d}}
\begin{document}
\begin{frontmatter}
\title{The Fox--Wright function in the case $m = 3$}
\author{Fábio Rodrigues Lucas}
\address{State University of Mato Grosso do Sul (UEMS)\\ORCID: \href{https://orcid.org/0000-0001-9786-9789}{0000-0001-9786-9789}}
\begin{abstract}
Craven and Csordas \cite{CC} proposed Conjecture 3.17, which asserts that, for every positive integer $m$, the Fox--Wright function $f_m$ has only real negative zeros, or equivalently, belongs to the Laguerre--P\'olya class of type I. Consequently, the sequence $\{\Gamma(mn+1)/\Gamma((m+1)n+1)\}_{n=0}^{\infty}$ is a meromorphic Laguerre multiplier sequence. In this paper, we prove this conjecture for the case $m=3$. The proof relies on an explicit integral representation of the normalized function and an application of Rouch\'e's theorem.
\end{abstract}
\end{frontmatter}

\section{Introduction and main result}

Following Craven and Csordas \cite[Section~2]{CC}, we first recall a few definitions and pertinent results concerning multiplier sequences and the Laguerre--P\'olya class.

To begin with, we associate with each sequence $\{\gamma_k\}_{k=0}^{\infty}$ of real numbers a linear operator $L$ whose action on monomials is defined by $L[x^k]:=\gamma_kx^k$, $k=0,1,2,\ldots$. Thus, if $p(x):=\sum_{k=0}^{n}a_kx^k$, then
\begin{equation}\label{eq:diagonal-operator}
 L[p(x)]=L\!\left[\sum_{k=0}^{n}a_kx^k\right]
 =\sum_{k=0}^{n}\gamma_ka_kx^k.
\end{equation}
In the classical setting, the problem (solved by P\'olya and Schur \cite{PolyaSchur}) is to characterize all real sequences $L=\{\gamma_k\}_{k=0}^{\infty}$, $\gamma_k\in\mathbb R$, such that if a polynomial $p(x)$ has only real zeros, then the polynomial $L[p(x)]$ also has only real zeros.

\begin{definition}\label{def:laguerre-polya}
A real entire function $\varphi(x):=\sum_{k=0}^{\infty}(\gamma_k/k!)x^k$ is said to be in the \emph{Laguerre--P\'olya class}, written $\varphi(x)\in\mathcal{LP}$, if $\varphi(x)$ can be expressed in the form
\begin{equation}\label{eq:lp-product}
 \varphi(x)=cx^ne^{-\alpha x^2+\beta x}
 \prod_{k=1}^{\infty}\left(1+\frac{x}{x_k}\right)e^{-x/x_k},
\end{equation}
where $c,\beta,x_k\in\mathbb R$, $c\neq0$, $x_k\neq0$, $\alpha\geq0$, $n$ is a nonnegative integer and $\sum_{k=1}^{\infty}1/x_k^2<\infty$. Finite or empty products are allowed. If $-\infty\leq a<b\leq\infty$ and if $\varphi(x)\in\mathcal{LP}$ has all its zeros in $(a,b)$ (or $[a,b]$), then we will use the notation $\varphi\in\mathcal{LP}(a,b)$ (or $\varphi\in\mathcal{LP}[a,b]$). If $\gamma_k\geq0$ (or $(-1)^k\gamma_k\geq0$ or $-\gamma_k\geq0$) for all $k=0,1,2,\ldots$, then $\varphi\in\mathcal{LP}$ is said to be of \emph{type I} in the Laguerre--P\'olya class, and we will write $\varphi\in\mathcal{LP}_{\mathrm I}$. If $\varphi\in\mathcal{LP}\setminus\mathcal{LP}_{\mathrm I}$, then $\varphi$ is said to be of \emph{type II} in the Laguerre--P\'olya class, and we will write $\varphi\in\mathcal{LP}_{\mathrm{II}}$. We will also write $\varphi\in\LP$ if $\varphi\in\mathcal{LP}_{\mathrm I}$ and $\gamma_k\geq0$ for all $k=0,1,2,\ldots$.
\end{definition}

\begin{definition}\label{def:multiplier-sequences}
A sequence $L=\{\gamma_k\}_{k=0}^{\infty}$ of real numbers is called a \emph{multiplier sequence of the first kind} or just a \emph{multiplier sequence} if, whenever the real polynomial $p(x)=\sum_{k=0}^{n}a_kx^k$ has only real zeros (i.e., $p\in\mathcal{LP}$), the polynomial $L[p(x)]=\sum_{k=0}^{n}\gamma_ka_kx^k$ also has only real zeros. A sequence $L=\{\gamma_k\}_{k=0}^{\infty}$ of real numbers is called a \emph{multiplier sequence of the second kind} if, whenever $p(x)$ has only real negative zeros, the polynomial $L[p(x)]$ has only real zeros.
\end{definition}

The motivation for the study of multiplier sequences is discussed in detail by Craven and Csordas \cite{CC}. A central objective is to identify and characterize linear operators that map polynomials having only real zeros to polynomials with the same property. In their work, Craven and Csordas considered specific entire functions belonging to the class of generalized Fox--Wright functions. In the notation adopted in \cite{CC}, the Fox--Wright function is defined by the series
\begin{equation}\label{eq:fox-wright-general}
 {}_p\Psi_q(x):=\sum_{k=0}^{\infty}
 \frac{\prod_{j=1}^{p}\Gamma(a_jk+b_j)}
 {\prod_{j=1}^{q}\Gamma(c_jk+d_j)}
 \frac{x^k}{k!},
\end{equation}
where $\Gamma$ denotes the gamma function and $p$ and $q$ are nonnegative integers. The parameters $a_j,b_j$ ($j=1,\ldots,p$) and $c_j,d_j$ ($j=1,\ldots,q$) are chosen so that the coefficients are well defined, and the series is considered in its domain of convergence. When $p=0$ or $q=0$, the corresponding product is interpreted as $1$.

We now consider the special case of \eqref{eq:fox-wright-general} obtained by setting
\[
 p=q=1,\qquad a_1=m,\qquad b_1=d_1=1,\qquad c_1=m+1,
 \qquad m=0,1,2,\ldots.
\]
Substituting these parameters into \eqref{eq:fox-wright-general}, we obtain
\begin{equation}\label{eq:family}
 f_m(x):=\sum_{k=0}^{\infty}\frac{\Gamma(mk+1)}{\Gamma((m+1)k+1)}\frac{x^k}{k!},
 \qquad m=0,1,2,\ldots.
\end{equation}
Craven and Csordas stated the following conjecture in \cite{CC}:
\begin{quote}
\textbf{Conjecture.} \textit{For each positive integer $m$, the Fox--Wright function $f_m(x)$ has only real negative zeros and whence the sequence $\{\Gamma(mk+1)/\Gamma((m+1)k+1)\}_{k=0}^{\infty}$ is a meromorphic Laguerre multiplier sequence.}
\end{quote}

Observe that $f_0(x)=J_0(2\sqrt{-x})$ is expressed in terms of the Bessel function $J_0$ (which has only real zeros) and $f_1(x)=\cosh(\sqrt{x})\in\LP$. For arbitrary positive integers $m\geq2$, $f_m(x)$ is an entire function of order $1/2$ (see the well-known formula \cite[p.~4]{Levin} or \cite[p.~9]{Boas}), and we can express $f_m(x)$ in terms of generalized hypergeometric functions; see \cite[p.~119 and Proposition~3.11]{CC}.

In \cite{CC}, Craven and Csordas also proved the conjecture for $m=2$, establishing the following result:
\begin{quote}
\textit{The entire function}
\[
 f_2(x)=\sum_{k=0}^{\infty}\frac{(2k)!}{(3k)!}\frac{x^k}{k!}\in\LP.
\]
\textit{In particular, the sequence $\{(2k)!/(3k)!\}_{k=0}^{\infty}$ is a meromorphic Laguerre multiplier sequence.}
\end{quote}

The purpose of this paper is to establish the case $m=3$ of the conjecture, as stated in the following theorem.

\begin{theorem}\label{thm:m3}
For $m=3$, the Fox--Wright function $f_m(x)$ has only real negative zeros, and hence the sequence $\{\Gamma(3k+1)/\Gamma(4k+1)\}_{k=0}^{\infty}$ is a meromorphic Laguerre multiplier sequence.
\end{theorem}

\section{Preliminary Results}

The main idea of the proof is to apply the classical Rouch\'e theorem, stated below. We then recall a cosine comparison lemma that will be used to establish our main result.

\begin{theorem}[Rouch\'e's theorem {\cite[p.~153]{Ahlfors}}]\label{thm:rouche-classical}
Let $D\subset\mathbb C$ be a bounded domain whose boundary is a piecewise smooth simple closed curve. Suppose that $f$ and $g$ are holomorphic on an open set containing $\overline D$. If
\[
 |g(z)|<|f(z)|\qquad\text{for every }z\in\partial D,
\]
then $f$ and $f+g$ have the same number of zeros in $D$, counted with multiplicity.
\end{theorem}

The following lemma is a consequence of the classical Duffin--Schaeffer theorem \cite{DuffinSchaeffer}; see also \cite[Section~4.3]{OlevskiiUlanovskii} for a proof based on Rouch\'e's theorem.

\begin{lemma}\label{lem:rouche}
Let $A>0$, and let $v\in L^1(0,1)$ be real and nonnegative almost everywhere. Suppose that $M=\int_0^1v(t)\dd t<A$. Then
\[
 H(z)=A\cos z-\int_0^1v(t)\cos(zt)\dd t
\]
is an even real entire function. It has exactly one zero, counted with multiplicity, in each strip $k\pi<\operatorname{Re}z<(k+1)\pi$, $k\in\mathbb Z$. This zero is real and simple, and there are no zeros on the boundary lines. Its positive zeros $\eta_j$ satisfy
\begin{equation}\label{eq:generalbound}
 \left|\eta_j-\left(j-\tfrac12\right)\pi\right|\leq\arcsin(M/A),\qquad j\geq1.
\end{equation}
\end{lemma}

To apply the cited result, set $F(z)=A^{-1}\int_0^1v(t)\cos(zt)\dd t$. This is a real entire function of exponential type at most $1$, with $|F(x)|\leq M/A<1$ for $x\in\mathbb R$. The zero assertions follow from the Duffin--Schaeffer theorem in the form discussed in \cite[Section~4.3]{OlevskiiUlanovskii}. The bound \eqref{eq:generalbound} follows immediately from $|\cos\eta_j|=|F(\eta_j)|\leq M/A$ and $(j-1)\pi<\eta_j<j\pi$.

\section{Proof of Theorem~\ref{thm:m3}}

Define the even entire function
\begin{equation}\label{eq:normalization}
 \Phi(z)=f_3\!\left(-\frac{64}{27}z^2\right)
 ={}_2F_3\!\left(\frac13,\frac23;\,\frac14,\frac12,\frac34;\,-\frac{z^2}{4}\right).
\end{equation}
To justify the second equality, write $(a)_n=\prod_{j=0}^{n-1}(a+j)$ for the rising factorial, with $(a)_0=1$. Grouping the factors of $(3n)!$ into blocks of three gives
\begin{align*}
 (3n)!
 &=\prod_{j=0}^{n-1}(3j+1)(3j+2)(3j+3)\\
 &=3^{3n}\prod_{j=0}^{n-1}
 \left(j+\tfrac13\right)\left(j+\tfrac23\right)(j+1)\\
 &=3^{3n}(\tfrac13)_n(\tfrac23)_n n!.
\end{align*}
Similarly,
\[
 (4n)!=4^{4n}(\tfrac14)_n(\tfrac12)_n(\tfrac34)_n n!.
\]
Dividing them and cancelling $n!$, we obtain
\begin{equation}\label{eq:factorial-ratio}
 \frac{(3n)!}{(4n)!}
 =\left(\frac{27}{256}\right)^n
 \frac{(\frac13)_n(\frac23)_n}
 {(\frac14)_n(\frac12)_n(\frac34)_n}.
\end{equation}
Thus the series \eqref{eq:family} with $m=3$ is a generalized hypergeometric series with argument $27x/256$.

We choose the argument $-z^2/4$, which occurs naturally in hypergeometric representations of Bessel functions and of the cosine function. It suffices to observe that, using the identity $(2n)!=4^n n!(\tfrac12)_n$, we obtain
\begin{equation}\label{eq:cosine-term}
 \frac{(-z^2/4)^n}{(\frac12)_n n!}
 =\frac{(-1)^n z^{2n}}{(2n)!},
\end{equation}
which is the $n$th term of the cosine series. This explains why the normalization is suited to the cosine comparison in Lemma~\ref{lem:rouche}. It also makes $\Phi$ even and maps every nonzero real $z$ to a negative value of $x$, thereby relating the real zeros of $\Phi$ to the negative zeros of $f_3$.

We aim to show that $\Phi(z)$ can be written in the form
\begin{equation}\label{eq:mainintegral}
 \Phi(z)=A\cos z-\int_0^1 w(t)\cos(zt)\dd t,
 \qquad z\in\mathbb C,
\end{equation}
with $A$ and $w$ satisfying all the hypotheses of Lemma~\ref{lem:rouche}. Set
\begin{equation}\label{eq:delta}
 A=\sqrt{\frac32},\qquad
 r=\frac{A-1}{A}=1-\sqrt{\frac23},\qquad
 \delta=\arcsin r\in(0,\pi/2).
\end{equation}
The value of $A$ is the normalization factor
$\Gamma(\tfrac14)\Gamma(\tfrac34)/[\Gamma(\tfrac13)\Gamma(\tfrac23)]$, evaluated below using Euler's reflection formula \cite[Eq.~5.5.3]{DLMF}. Since $\Phi(0)=1$, the desired representation requires $\int_0^1w(t)\dd t=A-1$. Thus $r$ is the ratio $M/A$ in Lemma~\ref{lem:rouche}, and $\delta$ is the corresponding bound for the displacement of the zeros.

Consider the function:
\begin{equation}\label{eq:weight}
 w(t)=\frac{5A}{72}t^{1/3}
 {}_2F_1\!\left(\frac{11}{12},\frac{17}{12};2;1-t^2\right),\qquad 0<t<1.
\end{equation}
We will prove that $w$ is positive and integrable, with
\begin{equation}\label{eq:mass}
 \int_0^1 w(t)\dd t=A-1<A.
\end{equation}
Thus \eqref{eq:mainintegral} is a cosine transform of the \emph{signed} measure $A\delta_1-w(t)\dd t$. Positivity is used for the density of the subtracted term; the full representing measure is not positive.

\begin{proposition}\label{prop:coefficients}
The function $\Phi$ defined by \eqref{eq:normalization} can be written as
\begin{equation}\label{eq:coscoeff}
 \Phi(z)=\sum_{n=0}^{\infty}a_n\frac{(-1)^n z^{2n}}{(2n)!},\qquad
 a_n=\frac{(\frac13)_n(\frac23)_n}{(\frac14)_n(\frac34)_n}.
\end{equation}
Let
\begin{equation}\label{eq:G}
 G(s)=\frac{\Gamma(s+\frac13)\Gamma(s+\frac23)}{\Gamma(s+\frac14)\Gamma(s+\frac34)},
 \qquad s\geq0.
\end{equation}
Then $a_n=AG(n)$ for every $n\geq0$, and $AG(0)=1$.
\end{proposition}

\begin{proof}
Using identities \eqref{eq:factorial-ratio} and \eqref{eq:cosine-term}, we immediately obtain \eqref{eq:coscoeff}. By $(a)_n=\Gamma(a+n)/\Gamma(a)$,
\[
 a_n=\frac{\Gamma(\frac14)\Gamma(\frac34)}
 {\Gamma(\frac13)\Gamma(\frac23)}G(n).
\]
Euler's reflection formula \cite[Eq.~5.5.3]{DLMF},
\[
 \Gamma(z)\Gamma(1-z)=\frac{\pi}{\sin(\pi z)},
 \qquad z\notin\mathbb Z,
\]
yields
\[
 \frac{\Gamma(\frac14)\Gamma(\frac34)}{\Gamma(\frac13)\Gamma(\frac23)}
 =\frac{\pi/\sin(\pi/4)}{\pi/\sin(\pi/3)}
 =\sqrt{\frac32}=A.
\]
Thus $a_n=AG(n)$, and the case $n=0$ gives $AG(0)=a_0=1$.
\end{proof}

\begin{proposition}\label{prop:density}
For every $s\geq0$,
\begin{equation}\label{eq:Gintegral}
 1-G(s)=\frac{5}{144}\int_0^1 x^{s-1/3}
 {}_2F_1\!\left(\frac{11}{12},\frac{17}{12};2;1-x\right)\dd x.
\end{equation}
The function $w$ defined by \eqref{eq:weight} is positive on $(0,1)$, is integrable there, and satisfies
\begin{equation}\label{eq:moments}
 AG(s)=A-\int_0^1 t^{2s}w(t)\dd t,\qquad s\geq0.
\end{equation}
In particular, its mass is given by \eqref{eq:mass}, and the representation \eqref{eq:mainintegral} holds for every $z\in\mathbb C$.
\end{proposition}

\begin{proof}
Gauss's summation formula \cite[Eq.~15.4.20]{DLMF} gives
\begin{equation}\label{eq:Gauss}
 G(s)={}_2F_1\!\left(-\frac1{12},\frac5{12};s+\frac23;1\right).
\end{equation}
In the series for \eqref{eq:Gauss}, every term of index $\ell\geq1$ is negative, since $(-\tfrac1{12})_\ell<0$ and all the other relevant factors are positive. Therefore
\begin{equation}\label{eq:positiveGauss}
 1-G(s)=-\sum_{\ell=1}^{\infty}
 \frac{(-\frac1{12})_\ell(\frac5{12})_\ell}
 {(s+\frac23)_\ell\,\ell!}.
\end{equation}
Euler's beta integral \cite[Eq.~5.12.1]{DLMF} gives, for $\ell\geq1$,
\[
 \frac1{(s+\frac23)_\ell}
 =\frac1{(\ell-1)!}\int_0^1x^{s-1/3}(1-x)^{\ell-1}\dd x.
\]
All resulting summands under the integral sign are nonnegative. Tonelli's theorem \cite[Theorem~2.37(a), p.~67]{Folland} thus applies to \eqref{eq:positiveGauss}. Setting $j=\ell-1$ and using
\[
\begin{gathered}
 -\left(-\frac1{12}\right)_{j+1}\left(\frac5{12}\right)_{j+1}
 =\frac5{144}\left(\frac{11}{12}\right)_j\left(\frac{17}{12}\right)_j,\\[4pt]
 (j+1)!=(2)_j,
\end{gathered}
\]
we obtain
\begin{align*}
 1-G(s)
 &=\frac5{144}\int_0^1x^{s-1/3}
 \sum_{j=0}^{\infty}
 \frac{(\frac{11}{12})_j(\frac{17}{12})_j}{(2)_j\,j!}(1-x)^j\dd x,
\end{align*}
which is \eqref{eq:Gintegral}. This argument also proves finiteness of the integral, since the convergent series \eqref{eq:positiveGauss} has finite sum.

Multiplying by $A$ and substituting $x=t^2$ gives \eqref{eq:moments}. Positivity of $w$ follows directly from the positive coefficients of its hypergeometric series on $0<1-t^2<1$. The case $s=0$ gives integrability and
\[
 \int_0^1w(t)\dd t=A(1-G(0))=A-1>0.
\]
Thus $w$ is positive and integrable on $(0,1)$, and its integral is $A-1<A$, as asserted in \eqref{eq:mass}.
Substituting \eqref{eq:moments} with $s=n$ into \eqref{eq:coscoeff} and integrating the cosine series term by term yields \eqref{eq:mainintegral} for every $z\in\mathbb C$, by dominated convergence with majorant $w(t)\cosh |z|$.
\end{proof}

\section{Proof of the main theorem and consequences}

We first establish the following more precise description of the zeros.

\begin{theorem}\label{thm:main}
For every integer $k$, the function $\Phi$ has exactly one zero, counted with multiplicity, in the strip
\[
 k\pi<\operatorname{Re}z<(k+1)\pi.
\]
This zero is real and simple, and no zero lies on a boundary line $\operatorname{Re}z=k\pi$. If $0<\zeta_1<\zeta_2<\cdots$ are its positive zeros, then
\begin{equation}\label{eq:localization}
 \left|\zeta_j-\left(j-\tfrac12\right)\pi\right|\leq\delta,
 \qquad j\geq1.
\end{equation}
All the zeros of $f_3$ are simple and negative, and are precisely
\begin{equation}\label{eq:xzeros}
 x_j=-\frac{64}{27}\zeta_j^2,\qquad j\geq1.
\end{equation}
Since $f_3$ has order $1/2$ and $f_3(0)=1$, it follows that $f_3\in\LP$.
\end{theorem}

\begin{proof}[Proof of Theorem~\ref{thm:main}]
By Proposition~\ref{prop:density}, we may apply Lemma~\ref{lem:rouche} to $\Phi$ with $v=w$ and $M=A-1$. This proves the assertion about the strips, simplicity, and \eqref{eq:localization}, since $M/A=r$.

If $f_3(x)=0$, then $x\neq0$ because $f_3(0)=1$. Choose $z$ such that $x=-64z^2/27$. Then $\Phi(z)=0$, so $z$ is real and nonzero, and hence $x<0$. Conversely, each positive zero $\zeta_j$ gives the zero \eqref{eq:xzeros}. The evenness of $\Phi$ shows that its negative zeros give the same set. Since the map $z\mapsto-64z^2/27$ has nonzero derivative at every nonzero $z$, it preserves the multiplicity of each corresponding zero. All zeros of $f_3$ are consequently simple.

As noted in Section~1, $f_3$ has order $1/2$. Since $f_3(0)=1$, Hadamard's factorization theorem and \eqref{eq:xzeros} give
\begin{equation}\label{eq:product}
 f_3(x)=\prod_{j=1}^{\infty}\left(1+\frac{27x}{64\zeta_j^2}\right).
\end{equation}
The partial products have only negative zeros and converge locally uniformly to $f_3$, so $f_3\in\LP$.
\end{proof}

\begin{corollary}\label{cor:multiplier}
The sequence
\[
 \gamma_n=\frac{\Gamma(3n+1)}{\Gamma(4n+1)},\qquad n\geq0,
\]
is a multiplier sequence. In particular, for every $N\geq1$, the Jensen polynomial
\begin{equation}\label{eq:Jensen}
 J_N(x)=\sum_{n=0}^{N}\binom{N}{n}\gamma_n x^n
\end{equation}
has only real negative zeros.
\end{corollary}

\begin{proof}
The exponential generating function of $(\gamma_n)$ is $f_3\in\LP$. The P\'olya--Schur characterization of multiplier sequences, recalled in \cite[Section 2]{CC}, proves the first assertion. Applying this multiplier sequence to $(1+x)^N$ proves real-rootedness of \eqref{eq:Jensen}. Its strictly positive coefficients exclude nonnegative zeros.
\end{proof}

\begin{remark}
The strict mass inequality in \eqref{eq:mass} excludes every nonreal zero. Extending this proof to other values of $m$ would require a suitable integral representation and an analogous strict comparison of masses.
\end{remark}

\section*{Acknowledgements}
The author is grateful to his doctoral advisor, Professor Dimitar Kolev Dimitrov, for his guidance, valuable advice, and support.

\section*{Declaration of generative AI and AI-assisted technologies in the manuscript preparation process}
The author used ChatGPT (OpenAI) to explore possible integral identities and proof strategies, assist with literature searches, and help draft and edit the manuscript in English and LaTeX. The author reviewed and edited the manuscript and takes full responsibility for its content, including the mathematical arguments and references.

\section*{Funding}
This research received no specific funding.

\section*{Declaration of competing interest}
The author declares no competing interests.

\section*{Data availability}
No empirical datasets were generated or analyzed in this theoretical study. The proof and the explicit formulas required to reproduce the mathematical argument are contained in the article.

\end{document}